\documentclass[11pt,a4paper,reqno]{amsart}
\usepackage[T1]{fontenc}
\usepackage{lmodern}
\usepackage{amssymb}
\usepackage{microtype}
\usepackage{needspace}
\usepackage[hmargin=36mm,vmargin=37mm,headsep=8mm]{geometry}
\usepackage[hidelinks]{hyperref}
\hypersetup{
  pdftitle={Independence of resultant length and direction above a threshold},
  pdfauthor={Jacopo Lenzi},
  pdfkeywords={directional statistics, characterization of distributions,
    resultant length, spherical uniformity, great subspheres, identifiability}
}

\theoremstyle{plain}
\newtheorem{theorem}{Theorem}[section]
\newtheorem{lemma}[theorem]{Lemma}
\numberwithin{equation}{section}

\title[Independence of resultant length and direction]
  {Independence of resultant length and direction\\ above a threshold}

\author{Jacopo Lenzi}
\address{Department of Biomedical and Neuromotor Sciences, University of
  Bologna, Via~San~Giacomo~12, 40126~Bologna, Italy}
\email{jacopo.lenzi2@unibo.it}
\thanks{ORCID: \href{https://orcid.org/0000-0003-2882-4223}{0000-0003-2882-4223}}

\date{December 24, 2026}

\begin{document}

\begin{abstract}
Let $R$ be the length of the sum of $n\ge2$ independent unit vectors in
$\mathbb R^p$ with a common Borel law. For fixed $n$ and $0\le c<n$, we classify
the laws for which $R$ and the direction of the sum are independent given $R>c$.
Within this class, $n$ and the conditional law of the direction determine the
population even if $c$ is unknown. At $c=0$ the population law is uniform on
the unit sphere of the span of its support, apart from point masses and, for
$n=2$, unequally weighted antipodal pairs. This answers two questions of Kent,
Mardia and Rao without assuming a density. For general $c$, the laws with infinite
support are precisely the finite mixtures of uniform laws on great subspheres of
the same positive dimension whose pairwise Euclidean distances are at least
$\sqrt{(n^2-c^2)/(n-1)}$. In $\mathbb R^3$ such a law is uniform on a great
circle or on the whole sphere, however close $c$ is to $n$. In $\mathbb R^4$ the
smallest cutoff for which the support can be the union of two distinct great
circles is $\sqrt{(n-1)^2+1}$. At this cutoff their planes must be orthogonal.
\end{abstract}

\maketitle

\section{The question}\label{sec:question}

Let $\mu$ be a Borel probability measure on the unit sphere of $\mathbb R^p$,
$p\ge2$. For a fixed integer $n\ge2$, take $X_1,\ldots,X_n$ independently with
law $\mu$ and put
\[
  S=\sum_{i=1}^n X_i,\qquad R=|S|,\qquad U=S/R\quad\text{on }\{R>0\}.
\]

Under an orthogonal transformation $T$ of $\mathbb R^p$, the pair $(R,U)$
becomes $(R,TU)$. For a uniform population the two pairs have the same law. Thus
$U$ is uniform whatever range of positive lengths we select, provided the
selection has positive probability. To what extent does independence alone
determine the population?

Write $K=\operatorname{supp}\mu$. For $0\le c<n$ the event $A_c=\{R>c\}$ has
positive probability, since all observations can fall in a small cap about any
point of $K$. Independence of $R$ and $U$ given $A_c$ means that raising the
cutoff from $c$ to any $r\in(c,n)$ leaves the conditional distribution of $U$
unchanged. Indeed, the intervals $(r,n]$, $c\le r<n$, generate the Borel sets of
$(c,n]$.

For a nonzero subspace $V$, write $\mathbb S(V)$ for its unit sphere and
$\lambda_V$ for uniform probability on $\mathbb S(V)$. On a line this gives
equal weight to the two unit vectors.

\Needspace{6\baselineskip}
\begin{theorem}\label{thm:positive}
Put $V=\operatorname{span} K$. For $n\ge3$, the length $R$ and direction $U$ are
independent given $R>0$ if and only if $\mu$ is a point mass or $\mu=\lambda_V$.
For $n=2$ the same holds except that the masses on an antipodal pair need not be
equal.
\end{theorem}

\Needspace{4\baselineskip}
On the circle, Bingham \cite{bingham} treated the case of two observations
without regularity assumptions. Kent, Mardia and Rao \cite[Theorem~1]{kmr}
assumed a density continuous almost everywhere and proved the characterization
for each fixed $n\ge2$. They conjectured \cite[p.~888]{kmr} that point masses
and symmetric antipodal laws exhaust the circular exceptions. This is the list
in Theorem~\ref{thm:positive} for $n\ge3$. With two observations from an
antipodal pair the only positive length is $2$, whatever the masses.

On higher-dimensional spheres, Kent, Mardia and Rao \cite[p.~888]{kmr} also
assumed that the density was bounded away from zero and conjectured that this
assumption could be dropped. Theorem~\ref{thm:positive} dispenses with the
density assumption altogether.

Gatto \cite[Lemma~3.1]{gatto} states the characterization for absolutely
continuous laws, citing \cite{kmr}. With uniform surface probability as the
angular reference measure, the factorization $w_{p,n}(u,r)=q_{p,n}(r)$ displayed
in \cite{gatto} already makes the direction uniform. Independence alone gives
$w_{p,n}(u,r)=g(u)q_{p,n}(r)$ with $g$ unknown. If the direction is also
uniform, the sum is rotation invariant. The population then inherits this
invariance, since its Laplace transform is the positive $n$th root of that of
the sum.

Kent, Mardia and Rao identify the angular density by considering samples with
$R$ close to $n$. Would independence on this part of the range alone force
uniformity?

\section{What the threshold permits}\label{sec:threshold}

Consider two orthogonal planes in $\mathbb R^4$. For each observation
independently, choose the first unit circle with probability $w\in(0,1)$ and the
second otherwise, and sample uniformly on the chosen circle.

Take $n=2$. Observations from different circles give $R=\sqrt{2}$. If we keep
only pairs with $R>\sqrt{2}$, the direction tells us which circle the pair came
from. On either circle the direction is uniform and independent of the length,
and the two circles give the same conditional distribution of lengths. Thus $R$
and $U$ are independent among the retained pairs.

On each circle the cutoff retains exactly half the pairs, those with positive
inner product. The two circles contribute to the conditional direction law in
the ratio $w^2:(1-w)^2$. If the first circle accounts for two thirds of the
observations, it accounts for four fifths of the retained pairs.

At any lower cutoff, up to null sets, $R=\sqrt{2}$ occurs exactly when the
direction lies off both circles. This event has conditional probability strictly
between zero and one, so independence fails.

For general $n$, consider a sample consisting of $n-1$ copies of $x$ and one of
$y$, with $|x|=|y|=1$. Then
\[
  R^2=|(n-1)x+y|^2=n^2-(n-1)|x-y|^2.
\]
This sample is retained precisely when $|x-y|<\delta$, where
\begin{equation}\label{eq:1}
  \delta=\left(\frac{n^2-c^2}{n-1}\right)^{1/2}.
\end{equation}

Two sets are $\delta$-separated if every point of one is at Euclidean distance
at least $\delta$ from every point of the other.

\Needspace{10\baselineskip}
\begin{theorem}\label{thm:threshold}
The length $R$ and direction $U$ are independent given $A_c$ if and only if
$\mu$ has one of the following forms.
\begin{enumerate}
\item An arbitrary law on a finite set of points at pairwise distances at least
  $\delta$.
\item Equal masses on two antipodal points.
\item\label{case:spheres} A finite mixture $\sum_{j=1}^k w_j\lambda_{V_j}$,
  where all $V_j$ have the same dimension $d\ge2$ and their unit spheres are
  pairwise $\delta$-separated. The weights are arbitrary positive numbers
  summing to one.
\end{enumerate}
\end{theorem}

The first case includes a single point and the third a single sphere. On an
antipodal pair the largest value of $R$ short of $n$ is $n-2$. Once $c\ge n-2$,
only constant samples are retained and the masses can be arbitrary.

Among laws with infinite support on the circle, independence at any one cutoff
characterizes the uniform law. The example with two circles needs all four
dimensions. In $\mathbb R^3$ two distinct planes through the origin have a line
in common, so a solution with infinite support is uniform on a great circle or
on the whole sphere.

More generally, for a given $d\ge2$, a mixture of two distinct components in
case~(\ref{case:spheres}) exists if and only if
\[
  p\ge2d \qquad\text{and}\qquad c\ge\sqrt{(n-1)^2+1}.
\]
Indeed, the two subspaces can meet only at zero. Also, for unit vectors $x$ and
$y$ in the respective subspaces, both $y$ and $-y$ belong to the second sphere.
Hence
\[
  \delta^2\le\min\{|x-y|^2,|x+y|^2\}=2-2|x\cdot y|\le2.
\]
This gives the stated bound on $c$. If $p\ge2d$, two orthogonal $d$-dimensional
subspaces attain it. At this cutoff all the subspaces in
case~(\ref{case:spheres}) must be mutually orthogonal.

For a fixed finite family of subspaces of common dimension $d\ge2$, the
separation condition holds for some $c<n$ if and only if $V_i\cap V_j=\{0\}$ for
$i\ne j$. Indeed, finitely many disjoint compact spheres have positive minimum
separation.

At $c=0$ only one sphere is possible in case~(\ref{case:spheres}). Since
$\delta>2$ for $n\ge3$ and $\delta=2$ for $n=2$, Theorem~\ref{thm:positive}
follows from Theorem~\ref{thm:threshold}.

\section{Separating the support}\label{sec:classes}

Assume conditional independence and write $A=A_c$, $\rho=\mathcal L(R\mid A)$
and $\nu=\mathcal L(U\mid A)$. The joint support under the conditional law is
the product of the marginal supports. Each configuration $(x,\ldots,x)$ with
$x\in K$ puts $(n,x)$ in this support, by continuity and the definition of $K$.
Conversely, if $u\in\operatorname{supp}\nu$, then $(n,u)$ belongs to the joint
support. Compactness of $K^n$ gives $n u=\sum_i x_i$ with $x_i\in K$. Taking the
inner product with $u$ forces every $x_i=u$. Hence
\begin{equation}\label{eq:2}
  \operatorname{supp}\nu=K.
\end{equation}

In particular, every configuration in $K^n$ with resultant length greater than
$c$ has its resultant direction in $K$.

Join two points of $K$ if their distance is strictly less than $\delta$, and put
points in the same class if they can be joined by a finite chain of such pairs.
The classes $K_j$ are relatively open and closed. There are finitely many by
compactness, and each has positive mass.

For unit vectors $x_1,\ldots,x_n$, the calculation preceding \eqref{eq:1}
extends to
\begin{equation}\label{eq:3}
  n^2-\left|\sum_i x_i\right|^2
    =\sum_{i<j}|x_i-x_j|^2.
\end{equation}

A sample meeting two or more classes has at least $n-1$ pairs from different
classes, since a class represented $\ell$ times contributes
$\ell(n-\ell)\ge n-1$ such pairs. Thus $n^2-R^2\ge(n-1)\delta^2=n^2-c^2$, so
$R\le c$.

On $A$ the direction belongs to the same class as the sample. Indeed, by
\eqref{eq:2} it belongs to $K$ and
\[
  \min_i|X_i-U|^2\le \frac1n\sum_i|X_i-U|^2
    =\frac{2(n-R)}n<\frac{2(n-c)}n\le\delta^2.
\]

Let $\mu_j=\mu(\cdot\mid K_j)$. On $A$, the events $\{U\in K_j\}$ and
$\{X_1,\ldots,X_n\in K_j\}$ coincide almost surely. Conditioning on $A$ and
$U\in K_j$ therefore amounts to sampling independently from $\mu_j$ and
conditioning on $A$. Independence is preserved within each class, and specifying
the class of $U$ leaves the conditional radial law $\rho$ unchanged.

\begin{lemma}\label{lem:patch}
Each class $L$ contains a nonempty relatively open subset of
$\mathbb S(\operatorname{span} L)$.
\end{lemma}

\begin{proof}
If $x,y$ are distinct, joined and nonantipodal, the shorter arc between them
lies in $K$. Otherwise a gap in the arc has endpoints $z,w\in K$ at distance
less than $\delta$. The direction of $(n-1)z+w$ lies strictly inside the gap and
belongs to $K$ by \eqref{eq:2} and \eqref{eq:3}, a contradiction. The arc lies
in the same class since each of its points is joined to $x$.

For $x\in L$ let $V_x$ be the span of $K\cap B(x,\delta)$, where $B$ denotes an
open Euclidean ball. Every smaller ball about $x$ gives the same span. For each
nonantipodal neighbor $y\ne x$, take a point $z$ on the shorter arc from $x$ to
$y$, distinct from $x$ but as close to it as desired. Then
$y\in\operatorname{span}\{x,z\}$. An antipode adds no dimension. Thus
$V_y\subseteq V_x$ for joined points $x,y$, by taking a sufficiently small ball
about $y$ inside $B(x,\delta)$. Symmetry and chaining give
$V_x=\operatorname{span}L$.

Choose a basis of this span from $K$ in an open cap about $x$ of angular radius
less than $\pi/2$ and chordal diameter less than $\delta$. The cap contains the
shorter arc between any two of its points. Iterating the arc property shows that
the directions of all strictly positive combinations of the basis vectors belong
to $L$. They form a relatively open subset of the sphere.
\end{proof}

A class spanning a line is a singleton or an antipodal pair. In the latter case,
the two points must be joined directly, so $\delta>2$, or equivalently
$c<n-2$. The class then exhausts $K$. If the odds
of the two signs are $b$ in the population, the binomial formula gives odds
$b^n$ at $R=n$ and $b^{n-2}$ at $R=n-2$. Both radii exceed $c$, so $b=1$.

A singleton gives $\rho=\delta_n$, the point mass at $n$. Any class containing
two distinct joined points gives positive probability to $c<R<n$ by \eqref{eq:3}
and continuity. Thus if one class is a singleton, all are.

It remains to consider a class whose span has dimension $d\ge2$. Identify this
span with $\mathbb R^d$, and write $\lambda$ for uniform probability on
$\mathbb S^{d-1}$. Until Section~\ref{sec:recovery}, $\mu$, $K$ and $\nu$ refer
to the population law, support and conditional direction law within this class.
The law $\rho$ is the same for all classes. We do not yet know that $d$ is.

\Needspace{9\baselineskip}
\section{From an open patch to the whole sphere}\label{sec:support}

Let
\[
  F(y)=\int e^{y\cdot x}\,\mu(dx),\qquad h(y)=\log F(y).
\]

Let $Q_y$ have density $e^{y\cdot S}/F(y)^n$ relative to the sample law. This
density factors over the observations, which remain independent with common mean
$\nabla h(y)$. Compactness justifies differentiation under the integral. The
unit length of each step gives $\Delta F=F$ and
$E_{Q_y}R^2=n+n(n-1)|\nabla h(y)|^2$. Thus, with $W(r)=(n^2-r^2)/(n(n-1))$, we
have
\begin{equation}\label{eq:4}
  \Delta h(y)=1-|\nabla h(y)|^2=E_{Q_y}W(R).
\end{equation}

For real $t$ set
\[
  \rho_t(dr)=\frac{e^{tr}\rho(dr)}{\int e^{ts}\rho(ds)},
  \qquad B(t)=\int W(r)\,\rho_t(dr).
\]

The function $B$ is bounded between $0$ and $n/(n-1)$ and is nonincreasing,
since $B'(t)=\operatorname{Cov}_{\rho_t}(W(R),R)\le0$.

On $A$ the tilt multiplies the product law $\rho(dr)\nu(du)$ by a factor
proportional to $e^{r y\cdot u}$. For the corresponding change of measure under
a uniform population, see Fisher \cite[pp.~301--302]{fisher} and Gatto
\cite[Section~3.2]{gatto}. Under $Q_y$, the conditional law of $R$ given $A$ and
$U=u$ is therefore $\rho_{y\cdot u}$. Hence
\begin{equation}\label{eq:5}
  \Delta h(y)=\int_A B(y\cdot U)\,dQ_y+
  \int_{A^c} W(R)\,dQ_y .
\end{equation}

For the second integral we need only the fact that the discarded samples have
$R\le c$, so $W(R)\ge W(c)\ge B(t)$ for every $t$. On $A$, monotonicity gives
$B(y\cdot U)\ge B(|y|)$. Thus
\begin{equation}\label{eq:6}
  \Delta h(y)\ge B(|y|)\qquad(y\in\mathbb R^d).
\end{equation}

\begin{lemma}\label{lem:support}
We have $\lim_{t\to\infty}tB(t)=d-1$ and $K=\mathbb S^{d-1}$.
\end{lemma}

\begin{proof}
For any $u\in K$, $\nabla h(au)\to u$ as $a\to\infty$. Indeed, $u$ uniquely
maximizes $u\cdot x$ on $K$ and every neighborhood of $u$ has positive mass. The
tilted population with density $e^{au\cdot x}/F(au)$ relative to $\mu$ therefore
concentrates at $u$.

Choose $v$ in the open patch supplied by Lemma~\ref{lem:patch}. Let $D$ be the
open ball of radius $\varepsilon/2$ about $v$, with $0<\varepsilon<1/2$ small
enough that $y/|y|\in K$ for every $y\in\overline D$ and
$c(1+\varepsilon)<n(1-2\varepsilon)$.

Then $\nabla h(ay)\to y/|y|$ for each $y\in\overline D$. To find the limiting
average of $a\Delta h(ay)$ over $D$, pointwise convergence on the boundary
suffices, since $|\nabla h|\le1$. Write $\eta$ for the outward unit normal and
$d\sigma$ for surface area. The divergence theorem, dominated convergence and
$\operatorname{div}(y/|y|)=(d-1)/|y|$ give
\begin{equation}\label{eq:7}
  \begin{aligned}
    I_a&=\frac1{|D|}\int_D a\Delta h(ay)\,dy
    =\frac1{|D|}\int_{\partial D}\nabla h(ay)\cdot\eta\,d\sigma\\
    &\longrightarrow J_\varepsilon=\frac1{|D|}\int_D\frac{d-1}{|y|}\,dy .
  \end{aligned}
\end{equation}

The cap $v\cdot x>1-\varepsilon/2$ has mass $p_0>0$ and gives, uniformly for
$y\in D$, $F(ay)\ge p_0 e^{a(1-\varepsilon)}$. On $A^c$ we have
$y\cdot S\le c(1+\varepsilon)<n(1-2\varepsilon)$. The same upper bound
$n(1-2\varepsilon)$ holds on $A$ when $y\cdot U\le1-2\varepsilon$. The union of
these events has $Q_{ay}$-probability at most $p_0^{-n}e^{-an\varepsilon}$. By
\eqref{eq:5}, \eqref{eq:6} and monotonicity,
\[
  aB(a(1+\varepsilon))\le I_a
    \le aB(a(1-2\varepsilon))+o(1).
\]

Putting $t=a(1+\varepsilon)$ on the left and $t=a(1-2\varepsilon)$ on the right
yields
\[
  (1-2\varepsilon)J_\varepsilon\le\liminf_{t\to\infty}tB(t)
    \le\limsup_{t\to\infty}tB(t)\le(1+\varepsilon)J_\varepsilon.
\]

Letting $\varepsilon\downarrow0$ gives $tB(t)\to d-1$. Since $B$ depends only on
$\rho$ and $n$, the spans of all the classes have the same dimension.

We used one patch of $K$ to find this limit. The bound \eqref{eq:6}, however,
holds in every direction. Write $H(u)=\max_{x\in K}u\cdot x$. In a direction
missing from $K$, the radial component of the tilted mean cannot exceed
$H(u)<1$, however large the tilt.

Integrating \eqref{eq:6} over the whole ball of radius $a$ about zero, applying
the divergence theorem and dividing by the boundary area gives
\begin{equation}\label{eq:8}
  a^{1-d}\int_0^a B(r)r^{d-1}\,dr
    \le \int u\cdot\nabla h(au)\,\lambda(du)
    \le \int H(u)\,\lambda(du)\le1 .
\end{equation}

Since $rB(r)\to d-1$ and $d\ge2$, the left side tends to one. Thus $H=1$
everywhere by continuity. For each unit $u$, compactness gives $x\in K$ with
$u\cdot x=1$, so $x=u$.
\end{proof}

\section{From full support to a density}\label{sec:density}

Full support alone does not ensure that caps of the same radius have comparable
masses as the radius tends to zero. To compare $\mu$ with $\lambda$, we shall
bound the ratio of the largest to the smallest value of $F(av)$ as $v$ ranges
over the unit sphere, uniformly in $a$.

\begin{lemma}\label{lem:density}
There is $M\ge1$ such that $M^{-1}\lambda\le\mu\le M\lambda$.
\end{lemma}

\begin{proof}
We shall need a bound on $B'$. Write $m_j(t)=E_{\rho_t}(n-R)^j$ for $j=1,2$.
Since $n-R\le(n-1)W(R)$, Lemma~\ref{lem:support} gives $m_1(t)=O(t^{-1})$.
Differentiation under the tilt gives
\[
  m_1'=m_1^2-m_2,\qquad
  m_2'=\operatorname{Cov}_{\rho_t}((n-R)^2,R)\le0.
\]

It follows that
\[
  \frac t2m_2(t)\le\int_{t/2}^t m_2(s)\,ds
    \le m_1(t/2)+\int_{t/2}^t m_1(s)^2\,ds=O(t^{-1}).
\]

Since $n(n-1)B=2nm_1-m_2$ and $m_2'\le0$, we have
\begin{equation}\label{eq:9}
  0\le -B'(t)\le\frac{-2m_1'(t)}{n-1}
    =\frac{2}{n-1}\operatorname{Var}_{\rho_t}R
    \le\frac{2m_2(t)}{n-1}=O(t^{-2}).
\end{equation}

For a unit vector $v$ write $g(a,v)=h(av)$ and $s=\partial_a g(a,v)$. For any
fixed $0<\eta<1$, cover the sphere by finitely many caps of chordal radius
$\eta/2$. Each has positive mass, and every cap of chordal radius $\eta$
contains one of them. If $p_\eta$ is the least of the masses in this finite
cover, then $p_\eta e^{a(1-\eta^2/2)}\le F(av)\le e^a$ for $a>0$. Hence
$g(a,v)/a\to1$ uniformly in $v$. The second derivative of $g$ in $a$ is a
variance under the tilted law. Convexity and $g(0,v)=0$ give
$s\ge g(a,v)/a\ge3/4$ for large $a$.

\Needspace{8\baselineskip}
Write $Z=v\cdot U$ on $A$ and $E=A\cap\{Z>1/2\}$. The same cap bound gives, for
some $\gamma>0$,
\begin{equation}\label{eq:10}
  Q_{av}(E^c)
    =O(e^{-\gamma a}),
\end{equation}
uniformly in $v$, since $v\cdot S\le\max(c,n/2)<n$ on $E^c$.

At an angular maximum or minimum of $g(a,\cdot)$, the tangential component of
$\nabla h(av)$ vanishes. Hence $\nabla h(av)=sv$. Since $B(aZ)\le B(a/2)$ on
$E$, \eqref{eq:4}, \eqref{eq:5} and \eqref{eq:10} give
\[
  0\le 1-s^2=\Delta h(av)=O(a^{-1}),
\]
so $1-s=O(a^{-1})$ at either extreme. An error of this order would still allow
the maximum and minimum of $g$ to drift apart like $\log a$. The same estimate
tells us how much we lose by replacing $B(aZ)$ with $B(a)$ in \eqref{eq:5}.

On $E$ we have $v\cdot S=RZ\le nZ$. Since $1-v\cdot S/n$ is nonnegative
everywhere,
\begin{equation}\label{eq:11}
  \int_E(1-Z)\,dQ_{av}
    \le E_{Q_{av}}[1-v\cdot S/n]=1-s=O(a^{-1}).
\end{equation}

On $E$, \eqref{eq:9} gives
\[
  0\le B(aZ)-B(a)\le a(1-Z)\sup_{a/2\le t\le a}|B'(t)|
    \le C(1-Z)/a .
\]

By \eqref{eq:11} the integral of the right side over $E$ is $O(a^{-2})$. The
error on $E^c$ is exponentially small by \eqref{eq:10}, since $B$ and $W$ are
bounded. Thus, uniformly over all angular extrema,
\begin{equation}\label{eq:12}
  s^2=1-B(a)+O(a^{-2}).
\end{equation}

The term $1-B(a)$ cancels when we subtract the two estimates. Since $s\ge3/4$,
the two radial derivatives differ by at most $C/a^2$.

Put $G_+(a)=\max_v g(a,v)$ and $G_-(a)=\min_v g(a,v)$. Both functions are
Lipschitz since $|s|\le1$. Wherever $G_+$ is differentiable, its derivative
equals $\partial_a g(a,v)$ for any maximizing $v$, since $G_+(b)-g(b,v)$ has a
minimum at $b=a$. The same argument applies to $G_-$. Integrating the bound on
$|G_+'-G_-'|$ gives
\begin{equation}\label{eq:13}
  \sup_{a\ge1}\big(G_+(a)-G_-(a)\big)<\infty .
\end{equation}

Finally let $\Phi_d(a)=\int e^{av\cdot x}\,\lambda(dx)$ for any unit $v$. By
rotation invariance and Fubini this is the mean of $F(av)$ over $v$. Thus
\eqref{eq:13} gives
\[
  M^{-1}\le\frac{F(av)}{\Phi_d(a)}\le M
\]
for all $a\ge1$ and $v$. The symmetric kernel $e^{av\cdot x}/\Phi_d(a)$ is an
approximate identity on the sphere \cite[Lemma~2]{ng}. Indeed, its mass where
$v\cdot x\le1-\eta$ tends uniformly to zero by comparison with the cap
$v\cdot x>1-\eta/2$, for $0<\eta<2$. The kernel averages of continuous functions
therefore converge uniformly to the functions themselves. By Fubini the measures
$F(av)\lambda(dv)/\Phi_d(a)$ converge weakly to $\mu$. Testing the bounds
against nonnegative continuous functions proves the lemma.
\end{proof}

\Needspace{12\baselineskip}
\section{The direction of nearly aligned samples}\label{sec:directions}

On the circle, Kent, Mardia and Rao \cite[Lemma~4.1 and Section~5]{kmr} obtained
the factor $f^n$ by examining the joint density near $R=n$. Working with the
events $\{R>r\}$ allows us to dispense with the continuity assumption on $f$.

Let $f$ be any probability density in $L^n(\lambda)$ on $\mathbb S^{d-1}$,
$d\ge2$. Write $P_f$ for the sample law and $P_0$ for the uniform sample law.
The following limit does not require independence of $R$ and $U$.

\begin{lemma}\label{lem:directions}
As $r\uparrow n$,
\begin{equation}\label{eq:14}
  \frac{P_f(U\in du,\ R>r)}{P_0(R>r)}
    \longrightarrow\ f(u)^n\lambda(du) \qquad \text{in total variation}.
\end{equation}
\end{lemma}

\begin{proof}
Write $T_r=P_0(\cdot\mid R>r)$. Under $T_r$, each $X_i$ and $U$ is marginally
uniform by rotation invariance. Also $\sum_i|X_i-U|^2=2(n-R)$. For any
continuous $b$,
\[
  \|f(X_i)-f(U)\|_{L^n(T_r)}
    \le 2\|f-b\|_{L^n(\lambda)}
    +\|b(X_i)-b(U)\|_{L^n(T_r)} .
\]

The last term tends to zero by uniform continuity. Approximation by continuous
functions shows that the left side tends to zero. Telescoping the product and
applying H\"older's inequality give
\[
  E_{T_r}\left|\prod_{i=1}^n f(X_i)-f(U)^n\right|
    \le\|f\|_{L^n(\lambda)}^{n-1}
  \sum_{i=1}^n\|f(X_i)-f(U)\|_{L^n(T_r)}
    \longrightarrow0.
\]

Since $dP_f/dP_0=\prod_i f(X_i)$ and $U$ is uniform under $T_r$, the expectation
on the left bounds the error in \eqref{eq:14} against every measurable test
function of absolute value at most one.
\end{proof}

Taking total masses in \eqref{eq:14} gives
$P_f(R>r)/P_0(R>r)\to J=\int f^n\,d\lambda$. Thus the limiting conditional
direction law has density $q=f^n/J$. Normalizing $q^{1/n}$ recovers $f$.

Return to our class and let $f=d\mu/d\lambda$. Lemma~\ref{lem:density} gives
$f\in L^n(\lambda)$ and $m=\operatorname{ess\,inf}_\lambda f>0$. By independence
the direction law is $\nu$ for every cutoff $r$ with $c\le r<n$. Hence
$\nu=q\lambda$. Put $C=P_f(A)/P_0(A)$. For every Borel set $E$ on the sphere,
\[
  C\int_E q\,d\lambda
    =\frac{P_f(U\in E,A)}{P_0(A)}
    \ge m^n\lambda(E).
\]

Indeed, $\prod_i f(X_i)\ge m^n$ almost surely under $P_0$. Thus $Cq\ge m^n$
almost everywhere. Taking essential infima gives $Cm^n/J\ge m^n$.

This is where we need $m>0$. In the higher-dimensional argument of Kent, Mardia
and Rao \cite[p.~888]{kmr} it was an assumption. Here it follows from
Lemma~\ref{lem:density}, so we can cancel $m^n$ and obtain $C\ge J$. In the
other direction, the arithmetic--geometric mean inequality and the uniform
marginals under $T_c$ give
\begin{equation}\label{eq:15}
  C=E_{T_c}\prod_i f(X_i)
    \le E_{T_c}\frac1n\sum_i f(X_i)^n=J .
\end{equation}

Equality forces $f(X_1)=\cdots=f(X_n)$ almost surely under $T_c$. Every point
has an open cap $D$ about it with $D^n\subset A$. On $D^n$ the equality holds
for almost every tuple under product surface measure, so $f$ is almost
everywhere constant on $D$ by Fubini. Overlapping caps have the same constant. A
finite cover and connectedness of the sphere give $f=1$ almost everywhere.

\Needspace{17\baselineskip}
\section{Completion of the proof and recovery of the population}\label{sec:recovery}

\begin{proof}[Proof of Theorem~\ref{thm:threshold}]
After normalization each class spanning at least two dimensions carries uniform
probability on its entire sphere. Lemma~\ref{lem:support} gives a common
dimension, and Section~\ref{sec:classes} gives the separation in \eqref{eq:1}
and the alternatives on a line. This proves necessity.

Conversely, for separated atoms a sample is retained only if all observations
coincide, by \eqref{eq:3}, and then $R=n$. On a symmetric antipodal pair sign
reversal gives equal probabilities to both directions at each positive radius.

For a mixture in case~(\ref{case:spheres}), \eqref{eq:3} again excludes mixed
samples on $A$. Within each sphere, orthogonal invariance gives a uniform
direction independent of length on $A$. Isometries between the subspaces give
the same conditional radial law $\rho$ on every sphere. The joint law given $A$
is therefore
\begin{equation}\label{eq:16}
  \rho\otimes
    \left(\sum_{j=1}^k\frac{w_j^n}{\sum_{i=1}^k w_i^n}\lambda_{V_j}\right).
\end{equation}
The weights are proportional to $w_j^n$ because all the spheres give the same
probability of retention.
\end{proof}

Given $n$, the law $\nu$ of the retained directions determines $\mu$ within the
class of solutions. Even the cutoff need not be known.

Let $C_1,\ldots,C_k$ be the connected components of $\operatorname{supp}\nu$.
Then
\[
  \mu=\frac{\displaystyle\sum_{j=1}^k p_j^{1/n}\,\nu(\cdot\mid C_j)}
            {\displaystyle\sum_{j=1}^k p_j^{1/n}},
  \qquad p_j=\nu(C_j).
\]
By \eqref{eq:2} the support of $\nu$ is $K$. If $K$ is infinite, the spheres in
Theorem~\ref{thm:threshold} are connected and pairwise separated by a positive
distance. Thus $C_j=\mathbb S(V_j)$ after relabeling. By \eqref{eq:16},
$\nu(\cdot\mid C_j)=\lambda_{V_j}$ and $p_j$ is proportional to $w_j^n$.

If $K$ is finite, the $C_j$ are singletons and $R=n$ has positive probability.
Independence then gives $\nu=\mathcal L(U\mid R=n)$. The resultant has length
$n$ precisely when all $n$ observations coincide, so $p_j$ is proportional to
$\mu(C_j)^n$.

\Needspace{19\baselineskip}
\section*{Acknowledgments}

OpenAI's ChatGPT was used for language editing and \LaTeX{} formatting;
responsibility for the mathematical content rests with the author.

\end{document}